\documentclass[10pt,a4paper]{article}
\usepackage{indentfirst}
\usepackage{authblk}
\usepackage[T1]{fontenc}
\usepackage{lmodern}
\usepackage{amsmath,amssymb,amsfonts,amsthm}
\usepackage{graphicx,xcolor,tikz,caption}
\usetikzlibrary{calc,decorations.pathreplacing,shapes.geometric}
\usepackage[hidelinks]{hyperref}

\theoremstyle{plain}
\newtheorem{theorem}{Theorem}[section]

\newtheorem{lemma}[theorem]{Lemma}
\newtheorem{corollary}[theorem]{Corollary}

\newcommand{\equ}[2]{\begin{equation}\label{#1}#2\end{equation}}

\newcounter{countcase}
\newcounter{countclaim}
\newcommand{\incase}{\par\smallskip\stepcounter{countcase}%
  \noindent{\bfseries Case \thecountcase.}\enspace}
\newcommand{\inclaim}{\par\medskip\stepcounter{countclaim}%
  \noindent{\bfseries Claim \thecountclaim.}\enspace}
\newcommand{\myproof}{\par\noindent{\itshape Proof.}\quad
  \setcounter{countclaim}{0}\setcounter{countcase}{0}\ignorespaces}
\newcommand{\proofend}{\unskip\nobreak\hfill\penalty50\hskip1em
  \hbox{}\nobreak\hfill$\Box$\par\smallskip}

\tikzset{%
  every picture/.style={font=\small,line cap=round,line join=round},
  dot/.style={circle,fill=black,inner sep=1.8pt,outer sep=0pt},
  region/.style={draw=black!80,rounded corners=4pt,line width=.55pt,fill=white},
  cut/.style={draw=black!80,rounded corners=3pt,line width=.6pt,fill=black!10},
  comp/.style={ellipse,draw,line width=.55pt,fill=white,inner xsep=6pt,inner ysep=5pt},
  boundary/.style={draw=black!75,dashed,line width=.6pt},
  edge/.style={line width=.6pt},
  boldedge/.style={line width=1.2pt},
arrow/.style={->,line width=.6pt}
}

\begin{document}

\title{The minimum degree of minimal $k$-factor-critical graphs}
\author{\small Xiao Zhao\thanks{Email: zhaoxiao05@126.com}}
\affil{\footnotesize
School of Mathematics and Statistics,
Henan Normal University, Xinxiang, China
}
\date{}
\maketitle

\begin{abstract}
A graph $G$ of order $n$ is said to be $k$-factor-critical, where $1\leq k<n$, if the removal of any $k$
vertices from $G$ leaves a graph with a perfect matching. A $k$-factor-critical graph $G$ is minimal if $G-e$ is
not $k$-factor-critical for any $e\in E(G)$. In 1998, Favaron and Shi [Australas. J. Combin. 17 (1998)
89-97] asked whether every minimal $k$-factor-critical graph has minimum degree $k+1$. In this paper, we give a positive answer to this question.
\end{abstract}

\noindent{\bf Keywords}\enspace Minimal $k$-factor-critical graph, perfect matching, minimum degree, vertex cut, odd component.

\section{Introduction}\label{sec:intro}

All graphs considered in this paper are finite, undirected and simple. Let $G$ be a graph with vertex set $V(G)$
and edge set $E(G)$. The order of $G$ is the cardinality of $V(G)$. Let $d_G(v)$ denote the degree of a vertex
$v$ in $G$, and let $\delta(G)$ denote the minimum degree of $G$.

For $X\subseteq V(G)$, let $G[X]$ be the subgraph of $G$ induced by $X$, and let $G-X=G[V(G)\setminus X]$. The
set of vertices in $V(G)\setminus X$ adjacent to at least one vertex of $X$ is denoted by $N_G(X)$. For
$X=\{v\}$, we write $N_G(v)$ for $N_G(\{v\})$. If $X$ and $Y$ are disjoint subsets of $V(G)$, then $E_G(X,Y)$
denotes the set of edges of $G$ with one end in $X$ and the other in $Y$. A component is odd or even according
as its order is odd or even. As usual, let $c_o(G)$ denote the number of odd components of $G$. A set $S$ of $k$
vertices is a $k$-vertex cut of $G$ if $G-S$ is disconnected. A clique is a set of pairwise adjacent vertices.
For convenience, we often identify a component with its vertex set.

A matching of $G$ is a set of edges of $G$ no two of which have a common end. A vertex is saturated by a
matching $M$ if it is incident with an edge of $M$. A perfect matching of $G$ is a matching saturating every
vertex of $G$. We regard the empty matching as a perfect matching of the graph of order zero.

A graph $G$ is factor-critical if $G-v$ has a perfect matching for every $v\in V(G)$. It is bicritical if
$G-\{u,v\}$ has a perfect matching for any two distinct vertices $u$ and $v$ of $G$. The notion of a
$k$-factor-critical graph was introduced independently by Yu~\cite{Yu} in 1993 and Favaron~\cite{Favaron} in
1996. A graph $G$ of order $n$ is said to be {\it $k$-factor-critical} if $G-X$ has a perfect matching for every
$X\subseteq V(G)$ with $|X|=k$, where $1\leq k<n$. Thus $1$-factor-critical and $2$-factor-critical graphs are
factor-critical and bicritical graphs, respectively. Clearly, $n$ and $k$ have the same parity. A
$k$-factor-critical graph $G$ is called {\it minimal} if $G-e$ is not $k$-factor-critical for any $e\in E(G)$.

Every $k$-factor-critical graph has minimum degree at least $k+1$~\cite{Favaron,Yu}. In 1998, Favaron and
Shi~\cite{FavaronShi} studied the minimum degree of a minimal $k$-factor-critical graph $G$ of order $n$. They
proved that
$
\delta(G)\leq \frac{n+k}{2}-1\hbox{ if }n\geq k+4,
\delta(G)\leq \frac{n+k}{2}-2\hbox{ if }n\geq k+6.
$
Together with the lower bound, these inequalities give $\delta(G)=k+1$ for $k=n-4$ and $k=n-6$, respectively.
The only $(n-2)$-factor-critical graph of order $n$ is $K_n$. Favaron and Shi also observed that the case $k=1$
follows from the odd ear decomposition of factor-critical graphs. They asked whether $\delta(G)=k+1$ holds for
all $k$. Zhang, Wang and Lou~\cite{ZhangWangLou} stated this question as a conjecture.

Guo and Zhang~\cite{GuoZhang8} confirmed the conjecture for $k=n-8$. Guo, Li, Lu
and Zhang~\cite{GuoLiLuZhang} proved it for claw-free graphs. They also showed that a $(k+1)$-connected minimal
$k$-factor-critical claw-free graph of order $n$ has at least $(k-1)n/(2k)$ vertices of degree $k+1$.
Guo and Zhang~\cite{GuoZhang10} settled the case $k=n-10$. Guo, Wu and Zhang~\cite{GuoWuZhang}
confirmed the conjecture for $k=2$ by proving that every minimal bicritical graph has at least four vertices of
degree three. Li, Lu and Zhang~\cite{LiLuZhang} confirmed the conjecture
for planar graphs. Zhao and Mao~\cite{ZhaoMao} characterized $k$-factor-critical graphs in terms of
forbidden subgraphs of their complements and proved the conjecture for triangle-free graphs of order $n$ with
$k\geq (n-8)/3$.

In this paper, we prove the following theorem, which confirms the conjecture of Favaron and Shi.

\begin{theorem}\label{thm:main}
Let $G$ be a minimal $k$-factor-critical graph of order $n$, where $1\leq k<n$. Then $\delta(G)=k+1$.
\end{theorem}

\section{Preliminaries}\label{sec:prelim}

We first recall two classical theorems on matchings.

\begin{theorem}[Hall~\cite{Hall}]\label{thm:hall}
Let $G$ be a bipartite graph with bipartition $(U,V)$. Then $G$ has a matching saturating every vertex of $U$ if
and only if $|N_G(X)|\geq |X|$ for every $X\subseteq U$.
\end{theorem}

\begin{theorem}[Tutte~\cite{Tutte}]\label{thm:tutte}
A graph $G$ has a perfect matching if and only if $c_o(G-X)\leq |X|$ for every $X\subseteq V(G)$.
\end{theorem}

The following two results are due to Favaron and Yu.

\begin{theorem}[\cite{Favaron,Yu}]\label{thm:connect}
Every $k$-factor-critical graph is $k$-connected and $(k+1)$-edge-connected.
\end{theorem}

\begin{theorem}[\cite{Favaron,Yu}]\label{thm:character}
Let $G$ be a graph of order $n$ and let $1\leq k<n$. Then $G$ is $k$-factor-critical if and only if
$
 c_o(G-S)\leq |S|-k
$
for every $S\subseteq V(G)$ with $|S|\geq k$.
\end{theorem}

\begin{corollary}\label{cor:neigh}
Let $G$ be a $k$-factor-critical graph and let $X$ be a nonempty subset of $V(G)$. If $|N_G(X)|\geq k$, then
$
 |N_G(X)|\geq k+c_o(G[X]).
$
In particular, if $G$ is $(k+1)$-connected and $|V(G)\setminus X|\geq k+1$, then
$
 |N_G(X)|\geq k+\max\{1,c_o(G[X])\}.
$
\end{corollary}

\myproof
Every component of $G[X]$ is a component of $G-N_G(X)$. The first assertion follows from
Theorem~\ref{thm:character} by taking $S=N_G(X)$. For the second assertion, either $N_G(X)=V(G)\setminus X$ or
$N_G(X)$ is a vertex cut of $G$. In both cases $|N_G(X)|\geq k+1$.
\proofend

Favaron and Shi gave the following characterization of minimal $k$-factor-critical graphs.

\begin{theorem}[\cite{FavaronShi}, Theorem~2.1]\label{thm:shi}
Let $G$ be a $k$-factor-critical graph. Then $G$ is minimal if and only if for every edge $e=xy$ of $G$ there
exists a set $T\subseteq V(G)\setminus\{x,y\}$ with $|T|\geq k$ such that
$$
 c_o(G-e-T)=|T|-k+2
$$
and $x$ and $y$ belong to different odd components of $G-e-T$.
\end{theorem}

In the proof of Theorem~\ref{thm:main} we shall apply the argument of Favaron and Shi to a single edge. We
include the details since we need a choice of $T$ for which $G-e-T$ has no even component.

\begin{corollary}\label{lem:delete}
Let $G$ be a $k$-factor-critical graph and let $e=xy\in E(G)$. If $G-e$ is not $k$-factor-critical, then there
exists a set $T\subseteq V(G)\setminus\{x,y\}$ with $|T|\geq k$ such that $G-e-T$ has exactly $|T|-k+2$
components, all of odd order, and $x$ and $y$ belong to different components. Moreover, for every $k$-element
subset $K$ of $T$, each perfect matching of $G-K$ contains $e$.
\end{corollary}

\myproof
By Theorem~\ref{thm:character}, we may choose $T$ of maximum cardinality subject to $|T|\geq k$ and
$c_o(G-e-T)>|T|-k$. Since $|V(G)|-k$ is even, $c_o(G-e-T)$ and $|T|-k$ have the same parity. Hence
$$
 |T|-k+2\leq c_o(G-e-T)\leq c_o(G-T)+2\leq |T|-k+2.
$$
Equality holds throughout. Thus neither end of $e$ belongs to $T$, and adding $e$ joins two odd components of $G-e-T$.

If $G-e-T$ has an even component, let $v$ be a vertex of this component. The deletion of $v$ produces at least
one more odd component. Consequently, $T\cup\{v\}$ also satisfies the two conditions in the choice of $T$, a
contradiction.

Let $K\subseteq T$ and $|K|=k$. If a perfect matching of $G-K$ avoids $e$, then each odd component of $G-e-T$
must be matched to a different vertex of $T\setminus K$. This is impossible, since there are $|T|-k+2$ such
components and only $|T|-k$ vertices in $T\setminus K$.
\proofend

\section{\texorpdfstring{Minimal $k$-factor-critical graphs with a $k$-vertex cut}{Minimal k-factor-critical graphs with a k-vertex cut}}\label{sec:cut}

Let $L$ be a $k$-vertex cut of a minimal $k$-factor-critical graph $G$ and let $A$ be a component of $G-L$.
We shall complete $L$ to a clique in $G[A\cup L]$. Since a perfect matching after the deletion of $k$ vertices
may contain an added edge, we need to consider the effect of deleting an edge of $G[A]$ in the resulting graph.

\begin{lemma}\label{lem:completion}
Let $G$ be a minimal $k$-factor-critical graph having a $k$-vertex cut. Choose a $k$-vertex cut $L$ of $G$ and
a component $A$ of $G-L$ such that $|A|$ is as small as possible. Let $H$ be obtained from $G[A\cup L]$ by
joining every pair of nonadjacent vertices of $L$. Then the following statements hold.
\begin{enumerate}
\item $H$ is a $(k+1)$-connected $k$-factor-critical graph.
\item If $e\in E(G[A])$ and $H-e$ is $k$-factor-critical, then $H-e$ has a $k$-vertex cut.
\end{enumerate}
\end{lemma}

\myproof
Let $B_0=V(G)\setminus(A\cup L)$. By the choice of $A$, $|B_0|\geq |A|$. Since $G-L$ has a perfect matching,
both $|A|$ and $|B_0|$ are even.

(i) Let $K$ be any set of $k$ vertices of $H$ and let $M$ be a perfect matching of $G-K$. Since
each edge of $M$ in $G[B_0]$ saturates two vertices of $B_0$ and $|B_0|$ is even, an even number of vertices
of $B_0$ are matched to vertices outside $B_0$. All these matching edges join $B_0$ to $L\setminus K$.
Delete from $M$ all edges incident with $B_0$. The vertices of $H-K$ left unsaturated are precisely those
of $L\setminus K$ matched to $B_0$ by $M$. Pairing them in $H[L\setminus K]$, we obtain a perfect matching
of $H-K$. Thus $H$ is $k$-factor-critical.


By Theorem~\ref{thm:connect}, $H$ is $k$-connected. Suppose that $H$ has a $k$-vertex cut $F$. Since
$H-L=G[A]$ is connected, $F\ne L$. Thus $F$ meets $A$ and all vertices of $L\setminus F$ lie in one
component of $H-F$. Any other component of $H-F$ is contained in $A\setminus F$ and is also a component of
$G-F$. Hence $F$ is a $k$-vertex cut of $G$ and $G-F$ has a component of order less than $|A|$, contrary to
the choice of $A$.

(ii) Let $e=xy\in E(G[A])$ and suppose that $H-e$ is $k$-factor-critical. By Theorem~\ref{thm:connect},
$H-e$ is $k$-connected. Suppose, to the contrary, that $H-e$ is $(k+1)$-connected.

\begin{figure}[htbp]
\centering
\begin{tikzpicture}[x=1cm,y=1cm,font=\small,
  boxline/.style={line width=.55pt},
  partline/.style={densely dotted,black!70,line width=.5pt}]

\fill[black!7] (4.9,0) rectangle (8.3,4.3);
\fill[black!20] (0,4.3) rectangle (13.2,5.2);

\draw[boxline] (0,0) rectangle (13.2,5.2);
\draw[boxline] (0,4.3)--(13.2,4.3);

\draw[partline] (4.9,0)--(4.9,5.2)
                (8.3,0)--(8.3,5.2);

\node at (2.45,5.55) {$A$};
\node at (6.60,5.55) {$L$};
\node at (10.75,5.55) {$B_0$};

\node[left] at (-.08,4.75) {$T$};
\node[left] at (-.08,2.15) {$G-e-T$};

\node at (2.45,4.75) {$|A\cap T|=a$};
\node at (6.60,4.75) {$|L\cap T|=k-h$};
\node at (10.75,4.75) {$|B_0\cap T|=b$};

\node at (2.45,3.86) {$A\setminus T$};
\node at (6.60,3.86) {$|L\setminus T|=h$};
\node at (10.75,3.86) {$B_0\setminus T$};

\foreach \t in {1.35,11.85}{
  \draw[boxline] (\t,3.05) ellipse (.99 and .40);
  \node at (\t,2.18) {$\vdots$};
  \draw[boxline] (\t,1.22) ellipse (.99 and .40);
}

\draw[boxline,rounded corners=11pt]
  (3.00,2.65) rectangle (7.94,3.45);

\node at (6.60,2.18) {$\vdots$};

\draw[boxline,rounded corners=11pt]
  (3.00,.82) rectangle (10.20,1.62);

\node at (3.95,1.22) {$D\cap A$};
\node at (6.60,1.22) {$D\cap L$};
\node at (9.25,1.22) {$D\cap B_0$};

\draw[dashed,line width=.85pt]
  (1.65,3.05)--(3.69,3.05)
  node[midway,above=0pt] {$e$};

\fill (1.65,3.05) circle (1.7pt)
  node[left=2pt] {$x$};

\fill (3.69,3.05) circle (1.7pt)
  node[right=2pt] {$y$};

\node at (1.35,.38) {$p$ components};
\node at (6.60,.38) {$j$ components};
\node at (11.85,.38) {$q$ components};

\end{tikzpicture}

\caption{The odd components of $G-e-T$.}
\label{fig:cut-components}
\end{figure}
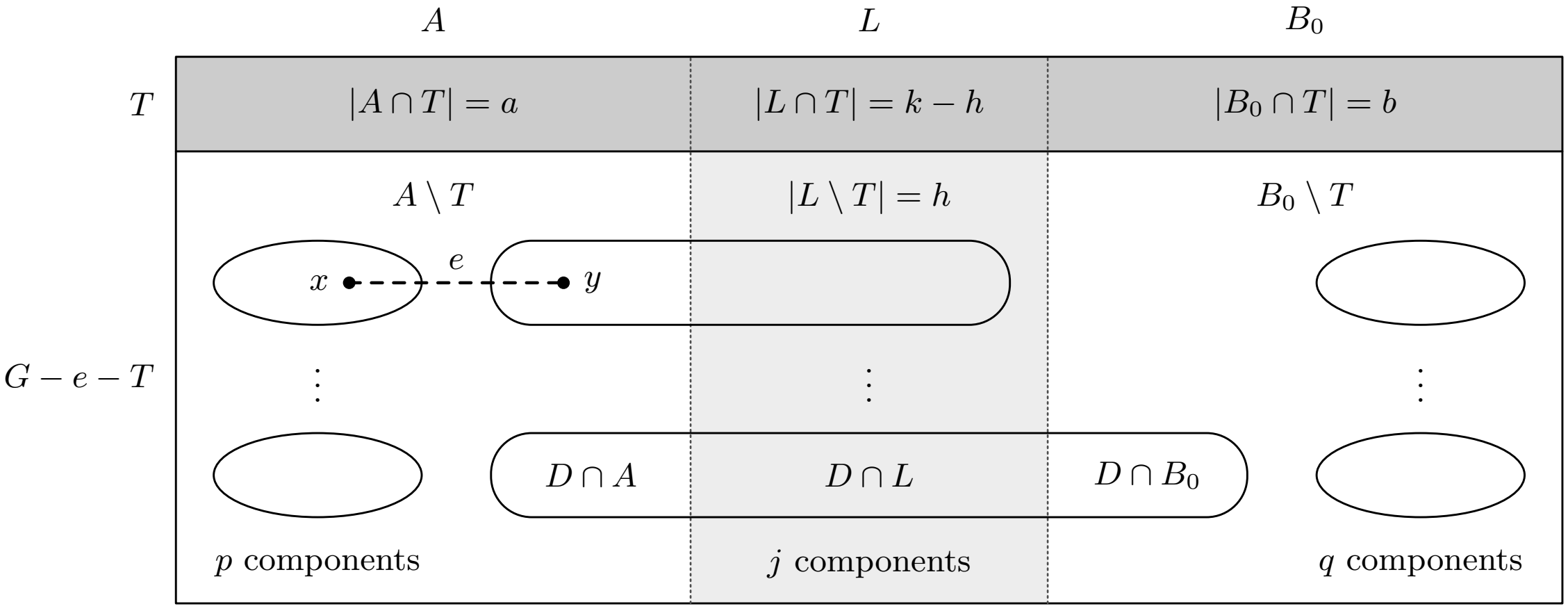

By the minimality of $G$, $G-e$ is not $k$-factor-critical. By Corollary~\ref{lem:delete}, there exists a set
$T\subseteq V(G)\setminus\{x,y\}$ such that $|T|\geq k$ and $G-e-T$ has exactly $|T|-k+2$ components,
all of odd order, with $x$ and $y$ in distinct components. Put
$$
 a=|A\cap T|,\qquad b=|B_0\cap T|,\qquad h=|L\setminus T|.
$$
Let $p$ and $q$ be the numbers of components of $G-e-T$ contained in $A$ and $B_0$, respectively, and let $j$
be the number of components meeting $L$ (see Fig.~\ref{fig:cut-components}). Since $|T|=a+b+k-h$, we have
\equ{eq:pqj}{p+q+j=a+b-h+2,\qquad j\leq h.}

If $p>0$, the $p$ components contained in $A$ remain odd components of $(H-e)-(T\cap(A\cup L))$.
When $h>0$, $T\cap(A\cup L)$ separates them from $L\setminus T$ in $H-e$. When $h=0$, this set contains $L$.
In either case, $|T\cap(A\cup L)|=a+k-h\geq k$. Similarly, if $q>0$, the $q$ components contained in $B_0$
remain odd components of $G-(T\cap(B_0\cup L))$ and $|T\cap(B_0\cup L)|=b+k-h\geq k$. Applying
Theorem~\ref{thm:character} to $H-e$ and $G$, respectively, we obtain
\equ{eq:pqbound}{p>0\ \Longrightarrow\ p\leq a-h,\qquad
                 q>0\ \Longrightarrow\ q\leq b-h.}

It follows that $j\geq2$. In fact, if $p=q=0$, the two components containing $x$ and $y$ both meet $L$.
Otherwise, by \eqref{eq:pqbound}, $a-p$ and $b-q$ are nonnegative and at least one of them is at least $h$.
Now \eqref{eq:pqj} gives $j\geq2$.

Let $D$ be a component of $G-e-T$ meeting $L$. If $D$ meets $A$, then
$$
 N_{H-e}(D\cap A)\subseteq (T\cap(A\cup L))\cup(D\cap L).
$$
There is a vertex of $L\setminus T$ in another component of $G-e-T$. Hence the set on the right separates
$D\cap A$ from this vertex in $H-e$. Since $H-e$ is $(k+1)$-connected, $a+k-h+|D\cap L|\geq k+1$.
If $D$ meets $B_0$, then $N_G(D\cap B_0)\subseteq (T\cap(B_0\cup L))\cup(D\cap L)$. The $k$-connectivity of
$G$ gives $b+k-h+|D\cap L|\geq k$. Consequently,
\equ{eq:Lbound}{
\begin{aligned}
 |D\cap L|&\geq h-a+1 &&\text{if }D\cap A\ne\varnothing,\\
 |D\cap L|&\geq h-b   &&\text{if }D\cap B_0\ne\varnothing.
\end{aligned}}

We claim that there are two distinct components $D_1$ and $D_2$ of $G-e-T$ meeting $L$ such that
$$
 |D_1\cap L|\geq h-a+p+1,\qquad |D_2\cap L|\geq h-b+q.
$$
There are at least two choices for $D_1$. If $p>0$, then $h-a+p+1\leq1$ by \eqref{eq:pqbound}, and any
component meeting $L$ will do. If $p=0$, the components containing $x$ and $y$ both satisfy the first
inequality by \eqref{eq:Lbound}.

If $q>0$, any component meeting $L$ satisfies the second inequality by \eqref{eq:pqbound}. If $q=0$ and
$B_0\setminus T\ne\varnothing$, choose a component meeting $B_0$. It meets $L$ and satisfies the second
inequality by \eqref{eq:Lbound}. Finally, if $B_0\subseteq T$, then $q=0$ and
$b=|B_0|\geq |A|\geq a+2$, since $x,y\in A\setminus T$. In this case $h-b+q<h-a+p+1$, so every choice for
$D_1$ also satisfies the second inequality. We may therefore choose $D_2$ first and then choose $D_1\ne D_2$.

Each of the remaining $j-2$ components meeting $L$ contains at least one vertex of $L\setminus T$. By
\eqref{eq:pqj},
$$
 h\geq |D_1\cap L|+|D_2\cap L|+j-2
   \geq (h-a+p+1)+(h-b+q)+j-2=h+1,
$$
a contradiction. This proves (ii).
\proofend

\section{\texorpdfstring{Structural properties of $(k+1)$-connected $k$-factor-critical graphs}{Structural properties of (k+1)-connected k-factor-critical graphs}}\label{sec:cross}

Let $G$ be a minimal $k$-factor-critical graph. If $G$ is $(k+1)$-connected, put $H=G$, $A=V(G)$ and
$L=\varnothing$. Otherwise, by Theorem~\ref{thm:connect}, $G$ has a $k$-vertex cut. In this case, let $L$, $A$
and $H$ be chosen as in Lemma~\ref{lem:completion}. In either case, $H$ is a $(k+1)$-connected
$k$-factor-critical graph and $H[A]=G[A]$ is connected. Moreover, $V(H)$ is the disjoint union of $A$ and
$L$, where $L$ is empty or is a clique of order $k$. We keep this notation throughout the rest of the paper.

For a nonempty subset $X$ of $V(H)$, let
$
 S=N_H(X), B=V(H)\setminus(X\cup S).
$
We say that $X$ {\it separates $A$} if both $X$ and $B$ meet $A$. We say that $X$ has {\it property (P)} if
$|S|=k+1$, or if all components of $H[X]$ are odd and $|S|=k+c_o(H[X])$.

\begin{lemma}\label{lem:proper}
Let $X$ be a set meeting $A$ and having property (P). Suppose that no proper subset of $X$ meeting $A$ has
property (P). Let $r$ be the number of components of $H[X]$. Then the following statements hold.
\begin{enumerate}
\item For each proper subset $Q$ of $X$ meeting $A$, $|N_H(Q)|\geq k+2$. If all components of $H[Q]$ are odd,
then $|N_H(Q)|\geq k+c_o(H[Q])+1$.
\item $|S|=k+r$. If $r\geq2$, all components of $H[X]$ are odd. Every odd component of $H[X]$ is factor-critical.
\item If $C$ is a component of $H[X]$ and $X\setminus C$ meets $A$, then $N_H(X\setminus C)=S$.
\end{enumerate}
\end{lemma}

\myproof
(i) Since $S\subseteq V(H)\setminus Q$ and $|S|\geq k+1$, the assertions follow from
Corollary~\ref{cor:neigh} and the fact that $Q$ does not have property (P).

(ii) If $r=1$, then $|S|=k+1$ by the definition of (P). If $r\geq2$, let $C$ be a component of $H[X]$
meeting $A$. By (i), $|S|\geq |N_H(C)|\geq k+2$. Hence all components of $H[X]$ are odd and $|S|=k+r$.

Let $C$ be an odd component of $H[X]$. Then all $r$ components of $H[X]$ are odd. Suppose that $H[C]$ is not
factor-critical. By Theorem~\ref{thm:tutte} and parity, there are a vertex $v\in C$ and a set
$U\subseteq C\setminus\{v\}$ such that $H[C]-v-U$ has at least $|U|+2$ odd components. Let $Q$ be the union of
these odd components and the other $r-1$ components of $H[X]$. Since $H[Q]$ has at least two components and
$L$ is a clique or is empty, $Q$ meets $A$. But $Q$ is a proper subset of $X$ and
$$
 |N_H(Q)|\leq |S|+|U|+1=k+r+|U|+1\leq k+c_o(H[Q]),
$$
contrary to (i).

(iii) In this case $r\geq2$. By (ii), $H[X\setminus C]$ has $r-1$ components, all of odd order. By (i),
$|N_H(X\setminus C)|\geq k+r=|S|$. Since $N_H(X\setminus C)\subseteq S$, equality holds.
\proofend

Let $e=xs$ be an edge of $H[A]$. If $H-e$ is not $k$-factor-critical, let $T$ be a set as in
Corollary~\ref{lem:delete}. Otherwise, $H\ne G$ by the minimality of $G$, and we take a $k$-vertex cut $T$
of $H-e$ by Lemma~\ref{lem:completion}(ii). In the latter case, $H-T$ is connected and $e$ is a bridge of
$H-T$. Thus $H-e-T$ has exactly two components, both of even order since $H-e-T$ has a perfect matching.

In either case, $H-e-T$ has exactly $|T|-k+2$ components. Let $D_x$ and $D_s$ be the distinct components
containing $x$ and $s$, respectively. Put
$$
 W=V(H)\setminus(T\cup D_x),\qquad Y=W\setminus D_s.
$$
Let $d$ denote the number of components of $H[W]$. Since $x\notin W$, adding $xs$ to $H-e-T$ does not
change the components in $W$. Thus $d=|T|-k+1$ and $N_H(W)\subseteq T\cup\{x\}$.

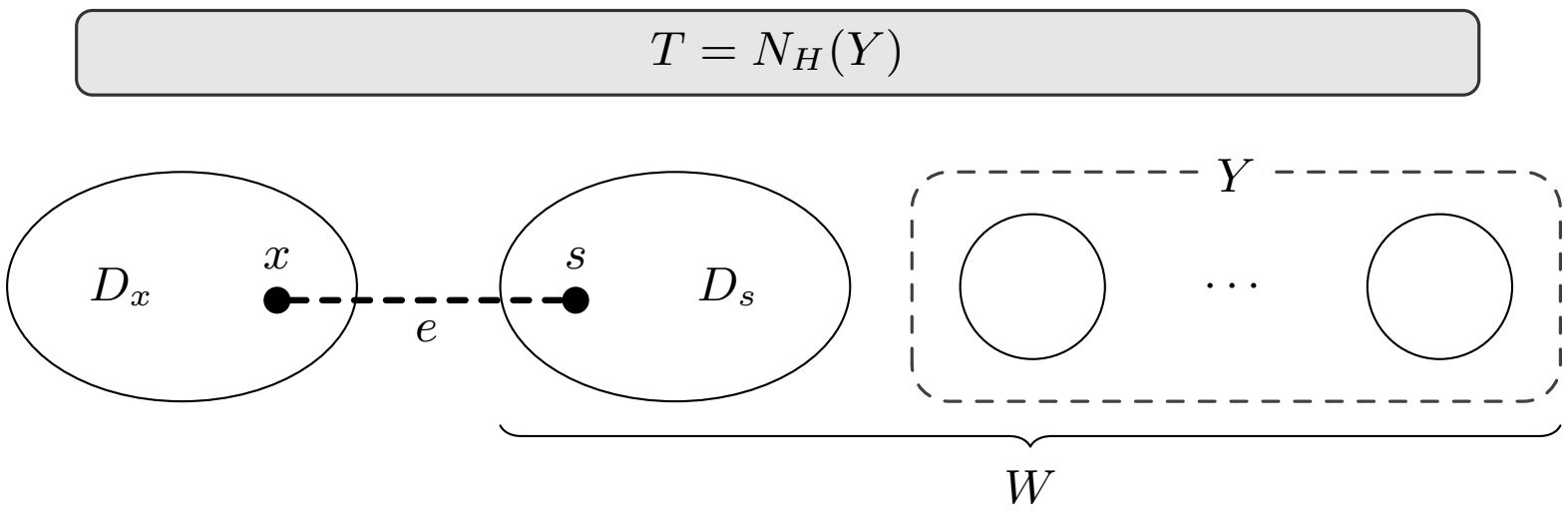
\begin{figure}[htbp]
\centering
\begin{tikzpicture}[x=1cm,y=1cm]
\draw[cut] (.55,2.05) rectangle (9.85,2.61);
\node at (5.2,2.33) {$T=N_H(Y)$};
\draw (1.25,.78) ellipse (1.16 and .76);
\draw (4.52,.78) ellipse (1.16 and .76);
\node at (.85,.78) {$D_x$};
\node at (4.87,.78) {$D_s$};
\node[dot,label=above:$x$] (x) at (1.88,.69) {};
\node[dot,label=above:$s$] (s) at (3.86,.69) {};
\draw[boldedge,dashed] (x)--(s) node[midway,below] {$e$};
\draw[boundary,rounded corners=7pt] (6.09,.02) rectangle (10.39,1.54);
\draw (6.89,.78) circle (.48) (9.59,.78) circle (.48);
\node at (8.24,.78) {$\cdots$};
\node[above,fill=white,inner sep=1pt] at (8.24,1.37) {$Y$};
\draw[decorate,decoration={brace,mirror,amplitude=4pt}] (3.36,-.14)--(10.39,-.14) node[midway,below=5pt] {$W$};
\end{tikzpicture}
\caption{The components of $H-e-T$ when $|T|>k$.}\label{fig:WY}
\end{figure}

If $|T|=k$, then $W=D_s$ and $N_H(W)=T\cup\{x\}$ by the $(k+1)$-connectivity of $H$. If $|T|>k$, then
all components of $H-e-T$ are odd (see Fig.~\ref{fig:WY}). In this case $H[W]$ and $H[Y]$ have $d$ and
$d-1$ odd components, respectively. By Corollary~\ref{cor:neigh},
$$
 |N_H(W)|\geq k+d=|T|+1,\qquad |N_H(Y)|\geq k+d-1=|T|.
$$
Since $N_H(W)\subseteq T\cup\{x\}$ and $N_H(Y)\subseteq T$, we have
\equ{eq:WYneigh}{N_H(W)=T\cup\{x\}\quad\hbox{for all }|T|\geq k,\qquad
 N_H(Y)=T\quad\hbox{if }|T|>k.}
Thus $W$ has property (P) and contains $s$. If $|T|>k$, then $Y$ is nonempty and also has property (P).

In the following two lemmas we take $x\in X$ and $s\in S\cap A$ and compare $X$ with $W$.

\begin{lemma}\label{lem:inter}
Let $X$ satisfy the hypotheses of Lemma~\ref{lem:proper}. Let $x\in X$ and $s\in S\cap A$ be adjacent, and
let $C_x$ be the component of $H[X]$ containing $x$. Suppose that $C_x\subseteq A$ and that $s$ has a
neighbor $y\in X\setminus\{x\}$, where $y\notin C_x$ if $H[X]$ is disconnected. Let $T$ be chosen for $e=xs$
as above and suppose that either $X\subseteq A$ or $|T|>k$. Then $|S\cap T|\leq k-1$.
\end{lemma}

\myproof
Suppose that $S\cap T$ contains a set $K$ of $k$ vertices. Let $M$ be a perfect matching of $H-K$. If $|T|>k$,
then every perfect matching of $H-K$ contains $e$ by Corollary~\ref{lem:delete}. If $|T|=k$, then $T=K$ and
$e$ is a bridge of $H-K$.

Suppose first that $H[X]$ is connected. An $x$-$y$ path in $H[X]$ together with $sx$ and $sy$ forms a cycle
in $H-K$. Hence $|T|>k$ and $xs\in M$. By Lemma~\ref{lem:proper}(ii), $S\setminus K=\{s\}$. Since there is
no edge between $X$ and $B$, $M$ induces perfect matchings of $H[X]-x$ and $H[B]$. In particular, $|X|$ is
odd. By Lemma~\ref{lem:proper}(ii), $H[X]$ is factor-critical. A perfect matching of $H[X]-y$ together with
$sy$ and the perfect matching of $H[B]$ gives a perfect matching of $H-K$ avoiding $e$, a contradiction.

Now suppose that $H[X]$ has $r\geq2$ components. By Lemma~\ref{lem:proper}(ii), these components are odd
and $|S\setminus K|=r$. Thus $M$ matches each of them to a distinct vertex of $S\setminus K$ and induces a
perfect matching of $H[B]$.

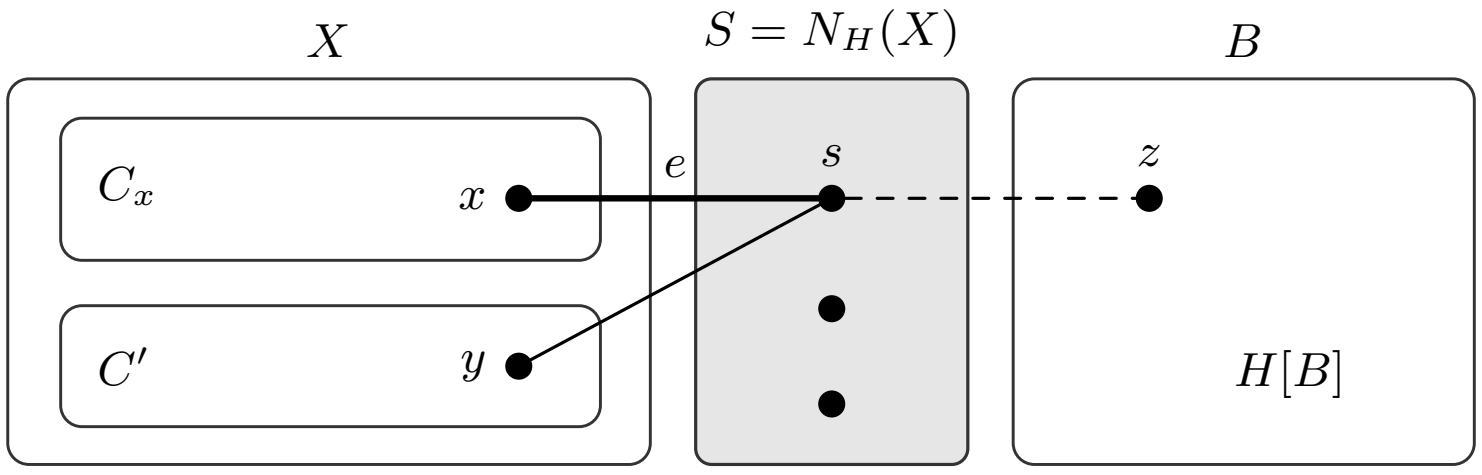
\begin{figure}[htbp]
\centering
\begin{tikzpicture}[x=1cm,y=1cm]
  \draw[region] (0,0) rectangle (4.25,2.55);
  \draw[cut] (4.55,0) rectangle (6.35,2.55);
  \draw[region] (6.65,0) rectangle (9.7,2.55);
  \node[above] at (2.12,2.57) {$X$};
  \node[above] at (5.45,2.57) {$S=N_H(X)$};
  \node[above] at (8.17,2.57) {$B$};
  \draw[region] (.35,1.35) rectangle (3.92,2.29);
  \draw[region] (.35,.25) rectangle (3.92,1.05);
  \node[anchor=west] at (.47,1.84) {$C_x$};
  \node[anchor=west] at (.47,.65) {$C'$};
  \node[dot,label=left:$x$] (x) at (3.38,1.76) {};
  \node[dot,label=left:$y$] (y) at (3.38,.65) {};
  \node[dot,label=above:$s$] (s) at (5.45,1.76) {};
  \node[dot] at (5.45,1.03) {};
  \node[dot] at (5.45,.40) {};
  \node[dot,label=above:$z$] (z) at (7.55,1.76) {};
  \draw[edge] (s)--(y);
  \draw[boldedge] (x)--(s) node[midway,above] {$e$};
  \draw[edge,dashed] (s)--(z);
  \node at (8.48,.60) {$H[B]$};
\end{tikzpicture}
\caption{The choice of the edge $xs$ when $r\geq 2$.}\label{fig:boundary}
\end{figure}

Choose a neighbor $y$ of $s$ in $X\setminus C_x$ and let $C'$ be the component of $H[X]$ containing $y$
(see Fig.~\ref{fig:boundary}). If $s$ has a neighbor in a component contained in $L$, choose $y$ to be
such a neighbor. At most one component of $H[X]$ is contained in $L$, since $L$ is a clique or is empty.

Let $J$ be the bipartite graph with bipartition $(U,S\setminus K)$, where $U$ consists of one vertex $c$ for
each component $C$ of $H[X]$. Join $c$ to $u\in S\setminus K$ in $J$ if and only if $u$ has a neighbor in $C$
in $H$. Denote the vertices corresponding to $C_x$ and $C'$ by $c_x$ and $c'$, respectively.

We show that $J-\{c',s\}$ has a perfect matching. Let $U'$ be a nonempty subset of $U\setminus\{c'\}$ and
let $Q$ be the union of the components corresponding to the vertices of $U'$. If $Q$ meets $A$, then
$|N_H(Q)|\geq k+|U'|+1$ by Lemma~\ref{lem:proper}(i). Since $N_H(Q)\subseteq S$, at least $|U'|$ of these
neighbors remain after deleting $K\cup\{s\}$. If $Q\subseteq L$, then $|U'|=1$ and $s$ has no neighbor in $Q$
by the choice of $C'$. By Corollary~\ref{cor:neigh}, $|N_H(Q)|\geq k+1$, and at least one neighbor remains.
As the two parts of $J-\{c',s\}$ have the same cardinality, the assertion follows from Theorem~\ref{thm:hall}.

Add $sc'$ to this matching. For each matching edge $uc$ of $J$, choose an edge $uv$ of $H$ with $v\in C$ and
a perfect matching of $H[C]-v$, which exists by Lemma~\ref{lem:proper}(ii). For $sc'$ we take $sy$. Together
with the perfect matching of $H[B]$, these edges and matchings give a perfect matching of $H-K$ avoiding $e$.
Hence $|T|=k$ and $X\subseteq A$.

In this case every nonempty union of components of $H[X]$ meets $A$. The same argument with $c_x$ in place of $c'$
gives a perfect matching of $J$ containing $sc_x$. Taking $sx$ for $sc_x$, we obtain a perfect matching of
$H-K$ containing $e$. But $e$ is the only edge of $H-K$ joining $D_x$ and $D_s$. A perfect matching
containing $e$ requires $|D_x|$ to be odd, whereas one avoiding $e$ requires $|D_x|$ to be even.
This contradiction completes the proof.
\proofend

\begin{lemma}\label{lem:cross}
Under the hypotheses of Lemma~\ref{lem:inter}, suppose further that every component
of $H[X]$ contained in $L$ meets $T$. Then $W\cap B=\varnothing$ and $|W|<|X|$. Moreover, if $X\subseteq A$
and $W$ meets $L$, then $T\setminus X\subseteq L$.
\end{lemma}

\myproof
Recall that $r$ and $d$ are the numbers of components of $H[X]$ and $H[W]$, respectively. Let $r_0$ be the
number of components of $H[X]$ contained in $W$, and let $d_0$ be the number of components of $H[W]$ contained
in $X$. Put $\ell=k-|S\cap T|$. By Lemma~\ref{lem:inter}, $\ell\geq1$. Since $|S|=k+r$ and $|T|=k+d-1$,
\equ{eq:diff}{|S\setminus T|=r+\ell,\qquad |T\setminus S|=d+\ell-1.}

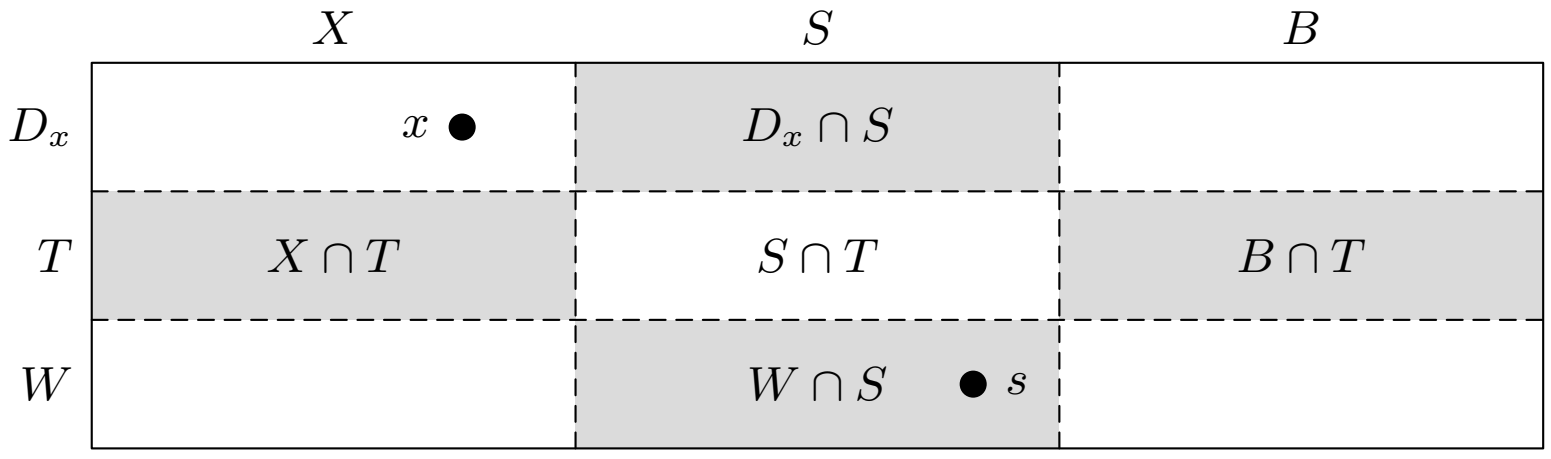
\begin{figure}[htbp]
\centering
\begin{tikzpicture}[x=1cm,y=.85cm]
\fill[black!14] (0,1) rectangle (3.2,2);
\fill[black!14] (3.2,0) rectangle (6.4,1);
\fill[black!14] (3.2,2) rectangle (6.4,3);
\fill[black!14] (6.4,1) rectangle (9.6,2);
\draw[thin] (0,0) rectangle (9.6,3);
\draw[densely dashed] (0,1)--(9.6,1) (0,2)--(9.6,2) (3.2,0)--(3.2,3) (6.4,0)--(6.4,3);
\foreach \a/\b in {1.6/X,4.8/S,8/B} \node[above] at (\a,3) {$\b$};
\node[left] at (0,2.5) {$D_x$};
\node[left] at (0,1.5) {$T$};
\node[left] at (0,.5) {$W$};
\node at (1.6,1.5) {$X\cap T$};
\node at (4.8,2.5) {$D_x\cap S$};
\node at (4.8,1.5) {$S\cap T$};
\node at (4.8,.5) {$W\cap S$};
\node at (8,1.5) {$B\cap T$};
\node[dot,label=left:$x$] at (2.45,2.50) {};
\node[dot,label=right:$s$] at (5.83,.50) {};
\end{tikzpicture}
\caption{The symmetric difference of $S$ and $T$.}\label{fig:crossing}
\end{figure}

Let $C$ be a component of $H[X]$ disjoint from $T$. By hypothesis, $C$ meets $A$. Since $N_H(C)\subseteq S$
and $|N_H(C)|\geq k+1$, $C$ has at least two neighbors in $S\setminus T$. Thus, even after deleting $xs$,
$C$ lies in a component of $H-e-T$ meeting $S$. In particular, every component of $H[W]$ contained in $X$
lies in a component of $H[X]$ meeting $T$.

We shall count the vertices in the four shaded sets in Fig.~\ref{fig:crossing}. Note that every component
of $H[W]$ other than $D_s$ is odd, since such a component exists only when $|T|>k$.

\inclaim {\it $|W\cap S|\leq |X\cap T|+r_0-d_0$.}

Let $C$ be a component of $H[X]$ meeting $T$ and suppose that $C$ contains exactly $i$ components of $H[W]$.
We have $|C\cap T|\geq i+1$. This is clear if $i=0$. If $i\geq1$, let $Q$ be the union of these $i$
components. None of them contains $s$, and hence they are all odd. Since $xs$ is the only edge joining
$W$ and $D_x$ in $H-T$, $N_H(Q)\subseteq T$. Also, $Q\subseteq C$ implies $N_H(Q)\subseteq C\cup S$. Thus
$$
 k+i\leq |N_H(Q)|\leq |C\cap T|+|S\cap T|
$$
by Corollary~\ref{cor:neigh}. It follows that $|C\cap T|\geq i+\ell\geq i+1$. If $C=C_x$, then $Q$ is a
proper subset of $X$ meeting $A$, since $C_x\subseteq A$ and $x\notin Q$. In this case Lemma~\ref{lem:proper}(i)
gives $|C_x\cap T|\geq i+1+\ell$.

Let $r_1$ be the number of components of $H[X]$ contained in $D_x$. Exactly $r-r_0-r_1$ components of $H[X]$
meet $T$, and they contain all the $d_0$ components of $H[W]$ contained in $X$. Summing the above inequalities,
we obtain
$$
 |X\cap T|\geq r-r_0-r_1+d_0.
$$
We show that
\equ{eq:firstcount}{|X\cap T|+|D_x\cap S|\geq r-r_0+d_0+\ell.}

If $r_1>0$, let $Q$ be the union of the $r_1$ components contained in $D_x$. The neighbor $y$ of $s$ in
$X\setminus\{x\}$ belongs to $T$ or to $D_s$. Thus $Q$ is a proper subset of $X$. Each of these $r_1$
components meets $A$ and, as $r\geq2$, each is odd. The only possible neighbor of $Q$ outside $T\cup D_x$
is $s$. Hence, by Lemma~\ref{lem:proper}(i),
$$
 k+r_1+1\leq |N_H(Q)|\leq |D_x\cap S|+|S\cap T|+1.
$$
Thus $|D_x\cap S|\geq r_1+\ell$, which gives \eqref{eq:firstcount}.

If $r_1=0$, then $C_x$ meets $T$ since $x\in D_x$. If $C_x$ contains $i\geq1$ components of $H[W]$,
the inequality $|C_x\cap T|\geq i+1+\ell$ proved above gives \eqref{eq:firstcount}. Otherwise, $C_x\cap D_x$ is a proper
subset of $X$ containing $x$. By Lemma~\ref{lem:proper}(i),
$$
 k+2\leq |N_H(C_x\cap D_x)|\leq |C_x\cap T|+|D_x\cap S|+|S\cap T|+1,
$$
where the last term accounts for $s$. Hence $|C_x\cap T|+|D_x\cap S|\geq1+\ell$. Adding the estimates for
the other components meeting $T$ gives \eqref{eq:firstcount}.

Since $|D_x\cap S|+|W\cap S|=r+\ell$ by \eqref{eq:diff}, Claim~1 follows from \eqref{eq:firstcount}.

\inclaim {\it If $r_0>0$ or $W\cap B\ne\varnothing$, then
$|W\cap S|+|B\cap T|\geq d-d_0+r_0+\ell$.}

Since there is no edge between $X$ and $B$, each of the $d-d_0$ components of $H[W]$ not contained in $X$
either meets $S$ or is contained in $B$.

Let $D$ be a component of $H[W]$ meeting $S$. If $D$ contains $i\geq1$ components of $H[X]$, let $Q$ be
their union. These components meet $A$ since they are disjoint from $T$. Moreover, $x\notin Q$, so $Q$ is a
proper subset of $X$ and $r\geq2$. By Lemma~\ref{lem:proper}(i) and (ii),
$$
 k+i+1\leq |N_H(Q)|\leq |D\cap S|+|S\cap T|.
$$
Thus $|D\cap S|\geq 1+i+\ell$. If $D$ contains no component of $H[X]$, we have $|D\cap S|\geq1$.
By the observation preceding Claim~1, all the $r_0$ components of $H[X]$ contained in $W$ occur in
components of $H[W]$ meeting $S$.

Suppose that $H[W]$ has $t\geq1$ components contained in $B$, and let $Q$ be their union. As none of them
contains $s$, all of them are odd. By Corollary~\ref{cor:neigh},
$$
 k+t\leq |N_H(Q)|\leq |B\cap T|+|S\cap T|.
$$
Hence $|B\cap T|\geq t+\ell$. Adding the estimates for the $d-d_0-t$ components meeting $S$ proves Claim~2.
If no component of $H[W]$ is contained in $B$ and $r_0>0$, the estimates for the components meeting $S$ alone
give the desired inequality.

It remains to consider the case where $r_0=0$, $W\cap B\ne\varnothing$ and no component of $H[W]$ is
contained in $B$. Choose a component $D$ of $H[W]$ meeting $B$. Then $D$ also meets $S$. Since $D\cap B$ has
no neighbor in $X$, the $(k+1)$-connectivity of $H$ gives
$$
 k+1\leq |N_H(D\cap B)|\leq |D\cap S|+|S\cap T|+|B\cap T|.
$$
Thus $|D\cap S|+|B\cap T|\geq1+\ell$. Each of the other $d-d_0-1$ components not contained in $X$ meets $S$.
This proves Claim~2.

By Claim~1 and \eqref{eq:diff},
\equ{eq:secondcount}{
 |W\cap S|+|B\cap T|\leq |X\cap T|+|B\cap T|+r_0-d_0=d-d_0+r_0+\ell-1.}
It follows from Claim~2 that $r_0=0$ and $W\cap B=\varnothing$. By Claim~1, $|W\cap S|\leq |X\cap T|$.
Since $x\in X\cap D_x$, we have
$$
 |W|=|W\cap X|+|W\cap S|\leq |W\cap X|+|X\cap T|=|X|-|X\cap D_x|<|X|.
$$

\begin{figure}[htbp]
\centering
\begin{tikzpicture}[x=1cm,y=.84cm]
\fill[black!17] (3.2,2) rectangle (6.4,4);
\fill[black!17] (6.4,2) rectangle (9.6,3);
\draw[thin] (0,0) rectangle (9.6,4);
\draw[densely dashed] (0,1)--(9.6,1) (0,2)--(9.6,2) (0,3)--(9.6,3)
(3.2,0)--(3.2,4) (6.4,0)--(6.4,4);
\draw[thick] (3.2,2)--(3.2,4)--(6.4,4)--(6.4,3)--(9.6,3)--(9.6,2)--cycle;
\foreach \a/\b in {1.6/X,4.8/S,8/B} \node[above] at (\a,4) {$\b$};
\node[left] at (0,3.5) {$D$};
\node[left] at (0,2.5) {$T$};
\node[left] at (0,1.5) {$W\setminus D$};
\node[left] at (0,.5) {$D_x$};
\node at (4.8,3.5) {$D\cap S$};
\node at (4.8,2.5) {$S\cap T$};
\node at (8,2.5) {$B\cap T$};
\node at (8,3.5) {$\varnothing$};
\node at (8,1.5) {$\varnothing$};
\node at (1.6,2.5) {$X\cap T$};
\node[dot,label=left:$x$] (x) at (2.5,.5) {};
\node[dot,label=right:$s$] (s) at (4.25,1.5) {};
\draw[boldedge,dashed] (x)--(s) node[pos=.64,below right=1pt,fill=white,inner sep=1.5pt] {$e$};
\end{tikzpicture}
\caption{The partition of the clique $L$.}
\label{fig:equality}
\end{figure}
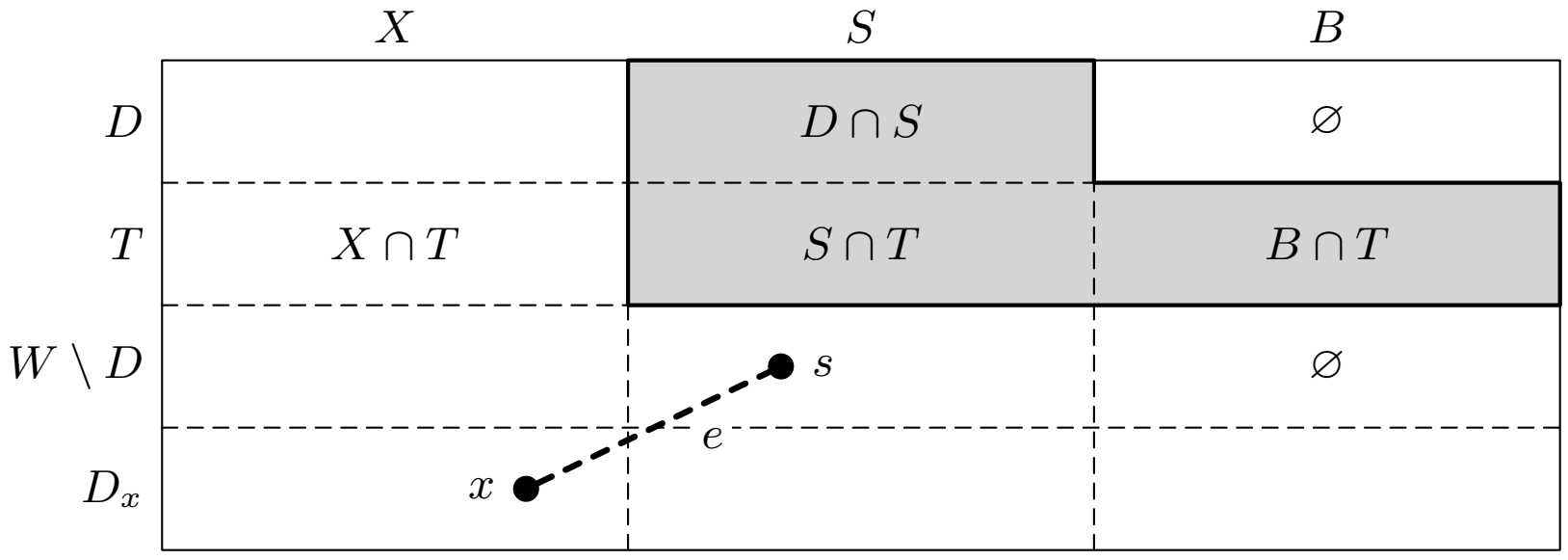

Finally, suppose that $X\subseteq A$ and $W$ meets $L$. Since $L$ is a clique and $x,s\in A$, all vertices
of $L\setminus T$ lie in a single component $D$ of $H[W]$. As $W\cap B=\varnothing$, $L\setminus T\subseteq
D\cap S$. Each of the other $d-d_0-1$ components of $H[W]$ not contained in $X$ meets $S$. By
\eqref{eq:secondcount} and $r_0=0$, $|D\cap S|+|B\cap T|\leq\ell$. Hence
$$
 k=|L|\leq |D\cap S|+|S\cap T|+|B\cap T|\leq \ell+|S\cap T|=k.
$$
It follows that $L=(D\cap S)\cup(S\cap T)\cup(B\cap T)$ (see Fig.~\ref{fig:equality}). In particular,
$T\setminus X=(S\cap T)\cup(B\cap T)\subseteq L$.
\proofend

\section{Proof of Theorem~\ref{thm:main}}\label{sec:proof}

Suppose, to the contrary, that $G$ is a minimal $k$-factor-critical graph with $\delta(G)\ne k+1$. By
Theorem~\ref{thm:connect}, $\delta(G)\geq k+2$. Let $H$, $A$ and $L$ be as in Section~\ref{sec:cross}. Since
all edges added in the construction of $H$ have both ends in $L$ and no vertex of $A$ has a neighbor outside
$A\cup L$ in $G$, we have
\equ{eq:high}{d_H(v)=d_G(v)\geq k+2\quad\hbox{for every }v\in A.}

We first observe that if $X\subseteq A$ satisfies the hypotheses of Lemma~\ref{lem:proper}, then each vertex
$s\in S$ has at least two neighbors in $X$. If $H[X]$ is disconnected, Lemma~\ref{lem:proper}(iii) implies
that $s$ has neighbors in at least two components of $H[X]$. If $H[X]$ is connected, then $|S|=k+1$ and
$|X|\geq2$ by \eqref{eq:high}. If $x$ is the only neighbor of $s$ in $X$, then
$N_H(X\setminus\{x\})\subseteq(S\setminus\{s\})\cup\{x\}$, contrary to Lemma~\ref{lem:proper}(i).

\begin{lemma}\label{lem:noseparate}
No subset of $A$ having property (P) separates $A$.
\end{lemma}

\myproof
Suppose that such a set exists and choose one, say $X$, of minimum cardinality. Let $S=N_H(X)$ and
$B=V(H)\setminus(X\cup S)$. Since $B$ meets $A$ and there is no edge between $X$ and $B$, every nonempty
subset of $X$ also separates $A$. Thus $X$ satisfies the hypotheses of Lemma~\ref{lem:proper}.

Since $H[A]$ is connected, there is an edge $sz$ with $s\in S\cap A$ and $z\in B\cap A$
(see the dashed edge in Fig.~\ref{fig:boundary}). Choose a neighbor $x$ of $s$ in $X$. By the observation
at the beginning of this section, $s$ has another neighbor in $X$, in a different component if $H[X]$ is
disconnected. Let $T$ be chosen for $e=xs$ as in Section~\ref{sec:cross}. Since $X\subseteq A$,
Lemma~\ref{lem:cross} gives $W\cap B=\varnothing$ and $|W|<|X|$.

If $z\notin T$, then $sz\in E(H-e-T)$ and $z\in D_s\subseteq W$, contrary to $W\cap B=\varnothing$.
Hence $z\in T\setminus X$. If $W$ meets $L$, Lemma~\ref{lem:cross} gives $T\setminus X\subseteq L$, contrary
to $z\in A$. Thus $W\subseteq A$.

If $|T|>k$, then $Y=W\setminus D_s$ is nonempty and has property (P). Since $N_H(Y)=T$ by
\eqref{eq:WYneigh}, $x$ lies outside $Y\cup N_H(Y)$. Thus $Y\subseteq A$ separates $A$. Since $|Y|<|X|$, this
contradicts the choice of $X$.

If $|T|=k$, then $W=D_s$. By \eqref{eq:high}, $D_s\ne\{s\}$, for otherwise $N_H(s)\subseteq T\cup\{x\}$.
As $xs$ is the only edge of $H-T$ joining $D_x$ and $D_s$, we have
$N_H(D_s\setminus\{s\})\subseteq T\cup\{s\}$. Since $x$ lies outside $D_s\cup T$, the $(k+1)$-connectivity
of $H$ gives equality. Hence $D_s\setminus\{s\}$ has property (P) and separates $A$. This again contradicts
the choice of $X$.
\proofend

\begin{corollary}\label{cor:positions}
Let $e=xs\in E(H[A])$ and let $T$ be chosen as in Section~\ref{sec:cross}. Then $|T|>k$, $Y$ meets $L$ and
$D_x\cup D_s\subseteq A$.
\end{corollary}

\myproof
Suppose that $|T|=k$. Then $D_x$ and $D_s$ are the only components of $H-e-T$. Since $L\setminus T$ is
empty or induces a complete graph, at least one of them, say $D_x$, is contained in $A$. As in the proof
of Lemma~\ref{lem:noseparate}, $D_x\setminus\{x\}$ is nonempty and its neighborhood is $T\cup\{x\}$. Thus
$D_x\setminus\{x\}$ has property (P) and separates $A$, with $s$ outside this set and its neighborhood.
This contradicts Lemma~\ref{lem:noseparate}.

Hence $|T|>k$. Now $Y$ is nonempty, has property (P) and has neighborhood $T$. Since $x,s\in A\setminus
(Y\cup T)$, Lemma~\ref{lem:noseparate} implies that $Y$ meets $L$. As $L\setminus T$ induces a complete graph
in $H-e-T$, $L\setminus T\subseteq Y$. Consequently, $D_x\cup D_s\subseteq A$.
\proofend

\noindent{\it Proof of Theorem~\ref{thm:main}.}\quad
\setcounter{countcase}{0}%
Since $|V(H)|\geq k+2$ and $|L|\leq k$, the connected graph $H[A]$ has at least one edge. By
Corollary~\ref{cor:positions}, $L\ne\varnothing$ and hence $|L|=k$. For any edge $xs$ of $H[A]$, the set $W$
defined in Section~\ref{sec:cross} has property (P), contains $s\in A$ and satisfies
$$
 |W|=|V(H)|-|T|-|D_x|\leq |A|+k-(k+1)-1=|A|-2.
$$

Among all sets meeting $A$ and having property (P), choose one, say $X$, of minimum cardinality. Then
$|X|\leq |A|-2$ and $X$ satisfies the hypotheses of Lemma~\ref{lem:proper}. Let $S=N_H(X)$ and
$B=V(H)\setminus(X\cup S)$. We consider two cases.

\incase $X\subseteq A$.

As $H[A]$ is connected and $X\ne A$, choose an edge $xs$ with $x\in X$ and $s\in S\cap A$. By the
observation at the beginning of this section, $s$ has a second neighbor in $X$, in a different component
if $H[X]$ is disconnected. Since $X\subseteq A$, Lemma~\ref{lem:cross} applies to $xs$.

\incase $X\cap L\ne\varnothing$.

Since $L$ is a clique, $L\subseteq X\cup S$ and hence $B\subseteq A$. Suppose that $H[X]$ is connected.
By Lemma~\ref{lem:proper}(ii), $|S|=k+1$. Thus
$$
 |B|=|A|+k-|X|-(k+1)\geq1.
$$
Since $N_H(B)\subseteq S$ and $H$ is $(k+1)$-connected, $N_H(B)=S$. It follows that $B$ has property (P)
and separates $A$, contrary to Lemma~\ref{lem:noseparate}.

Thus $H[X]$ is disconnected. Since $L$ is a clique, exactly one component of $H[X]$, say $C_0$, meets $L$.
By Corollary~\ref{cor:neigh}, $|N_H(C_0)|\geq k+1$. As $N_H(C_0)\subseteq S$ and $|L|=k$, some vertex
$s\in S\cap A$ has a neighbor $y\in C_0$. All the other components of $H[X]$ are contained in $A$. By
Lemma~\ref{lem:proper}(iii), $N_H(X\setminus C_0)=S$. Hence $s$ has a neighbor $x\in X\setminus C_0$.
The component $C_x$ of $H[X]$ containing $x$ is contained in $A$.

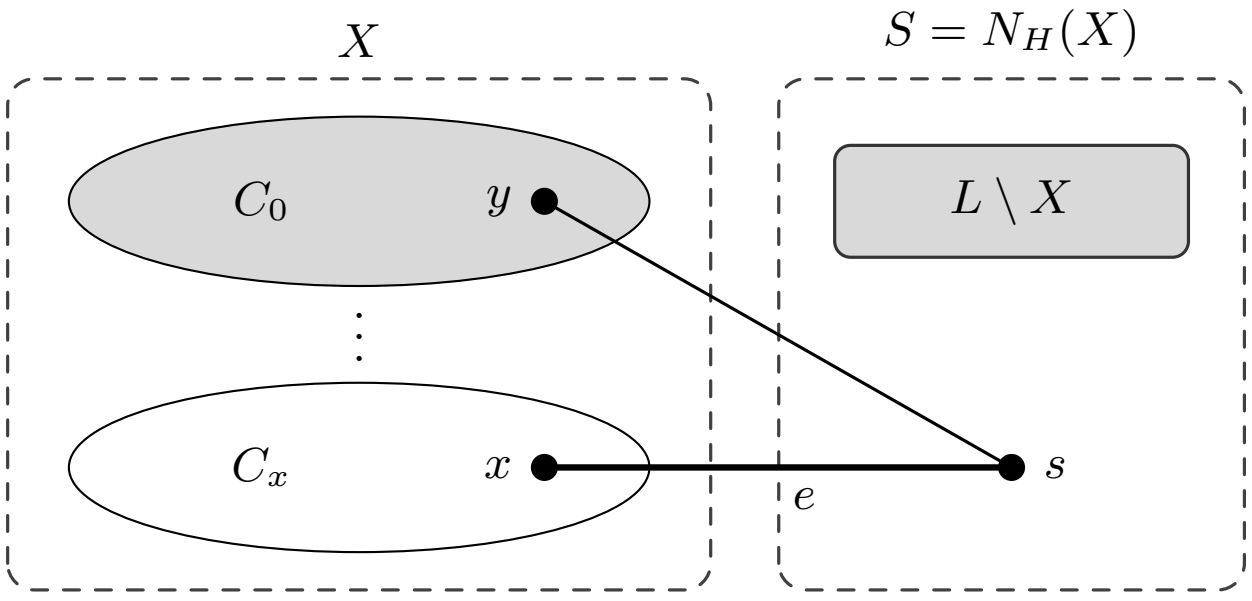
\begin{figure}[htbp]
\centering
\begin{tikzpicture}[x=1cm,y=1cm]
\draw[boundary,rounded corners=5pt] (0,0) rectangle (4.65,3.38);
\draw[boundary,rounded corners=5pt] (5.10,0) rectangle (8.18,3.38);
\node[above] at (2.325,3.40) {$X$};
\node[above] at (6.64,3.40) {$S=N_H(X)$};
\draw[fill=black!15] (2.325,2.57) ellipse (1.92 and .56);
\draw (2.325,.81) ellipse (1.92 and .56);
\node at (1.68,2.57) {$C_0$};
\node at (1.68,.81) {$C_x$};
\node at (2.325,1.78) {$\vdots$};
\draw[cut,fill=black!15] (5.47,2.20) rectangle (7.81,2.94);
\node at (6.64,2.57) {$L\setminus X$};
\node[dot,label=left:$y$] (y) at (3.55,2.57) {};
\node[dot,label=left:$x$] (x) at (3.55,.81) {};
\node[dot,label=right:$s$] (s) at (6.64,.81) {};
\draw[edge] (y)--(s);
\draw[boldedge] (x)--(s) node[pos=.56,below] {$e$};
\end{tikzpicture}
\caption{The choice of $s$ when $C_0\subseteq L$.}\label{fig:last}
\end{figure}

Let $T$ be chosen for $e=xs$ as in Section~\ref{sec:cross}. By Corollary~\ref{cor:positions}, $|T|>k$ and
$D_s\subseteq A$. If $C_0\subseteq L$, then $y\in T$, for otherwise $sy\in E(H-e-T)$ and $y\in D_s$,
a contradiction (see Fig.~\ref{fig:last}). If $C_0$ meets $A$, no component of $H[X]$ is contained in $L$.
Thus in either event every component of $H[X]$ contained in $L$ meets $T$.

In both cases, Lemma~\ref{lem:cross} gives $|W|<|X|$ for the chosen edge $xs$. But $W$ has property (P)
and $s\in W\cap A$, contrary to the choice of $X$. This completes the proof.
\proofend

\section*{Acknowledgements}

This work was supported by the National Natural Science Foundation of China (Grant No. 12101203).

\section*{Conflicts of Interest}

The author declares no conflicts of interest.

\section*{Data Availability Statement}

Data sharing is not applicable to this article
as no datasets were generated or analyzed
during the current study.

\end{document}